\documentclass[a4paper,reqno,12pt]{amsart}
\usepackage{mathrsfs}
\usepackage{txfonts}
\usepackage{amssymb}
\usepackage{amsfonts,amsthm,stmaryrd,esint,extarrows,chemarrow,esint,color,xcolor}
\usepackage{amsmath}  
\usepackage{empheq}
\usepackage{cases}
\usepackage[ruled]{algorithm2e}
\SetAlgoLined
\usepackage{amssymb}
\usepackage[numbers,sort&compress]{natbib}
\usepackage{booktabs,tabularx}
\usepackage{hyperref}
\usepackage{graphicx} 
\usepackage{subcaption}
\newtheorem{Theorem}{Theorem}[section]

\newtheorem{Remark}{Remark}[section]

\numberwithin{equation}{section}
\usepackage[left=1 in, right=1 in,top=1 in, bottom=1 in]{geometry}
\usepackage{float} 

\def\XXint#1#2#3{{\setbox0=\hbox{$#1{#2#3}{\int}$ }
\vcenter{\hbox{$#2#3$ }}\kern-.6\wd0}}

\def\r3{\mathbb{R}^3}

\def\le{\leqslant}
\def\ge{\geqslant}

\makeatletter
\@namedef{subjclassname@2020}{\textup{2020} Mathematics Subject Classification}
\makeatother

\allowdisplaybreaks
\begin{document}

\bibliographystyle{plain}

\title[I\MakeLowercase{ncompressible} V\MakeLowercase{iscoelastic} F F\MakeLowercase{lows}]{A Fully Discrete Energy-Stable Finite Volume Scheme Based on the DRLM Framework for Incompressible Viscoelastic Flows}

\author{Yingxia Xiao}

\address{School of Mathematical Sciences, South China Normal University, Guangzhou, Guangdong 510631, China}
\email[Y. Xiao]{1466708648@qq.com}

\author{Yan Yu}

\address{School of Mathematical Sciences, South China Normal University, Guangzhou, Guangdong 510631, China}
\email[Y. Yu]{2180427693@qq.com}

\author{Yong Wang}

\address{School of Mathematical Sciences, South China Normal University, Guangzhou, Guangdong 510631, China}
\email[Y. Wang]{wangyongxmu@163.com}

\author{Changjuan Zhang}

\address{School of Mathematical Sciences, Key Laboratory of Mathematical Fundation and Computation in Nonlinear Sciences of Guangdong Higher Education Institutes, South China Normal University, Guangzhou, Guangdong 510631, China}
\email[C. Zhang]{cjzhang@m.scnu.edu.cn}

\thanks{Corresponding author: Yong Wang (wangyongxmu@163.com), Changjuan Zhang (cjzhang@m.scnu.edu.cn)}

\begin{abstract}
We extend the dynamically regularized Lagrange multiplier (DRLM) framework to an incompressible viscoelastic fluid model formulated in terms of the deformation gradient. We derive a first order time discrete DRLM scheme that preserves a corresponding modified energy law, and then discretize the resulting system in space using a finite volume method. The resulting fully discrete scheme satisfies a discrete modified energy dissipation relation. The computation reduces to two linear subproblems and a scalar equation for the auxiliary variable at each time step. Numerical experiments are conducted to examine the numerical behavior and applicability of the proposed scheme. Spatial and temporal self-convergence tests are performed to assess the convergence behavior of the numerical solutions. The results show first order temporal convergence on sufficiently refined time step levels, while higher spatial convergence rates are observed for the smooth short time test. The discrete energy relation is also verified numerically, and the influence of the regularization parameter $\theta$ on the deviation of the auxiliary variable $q$ from unity is investigated. Finally, numerical simulations of a two-dimensional constriction expansion channel are presented to demonstrate the applicability of the scheme to incompressible viscoelastic flows with different initial flow intensities.
\end{abstract}


\maketitle

\section{Introduction}

Viscoelastic fluids exhibit both viscous and elastic characteristics and arise naturally in many industrial and engineering applications. Typical examples include polymer melts, polymer solutions, and other complex fluids. The mathematical modeling and numerical simulation of viscoelastic flows are therefore of considerable interest; see, for example, Larson~\cite{Larson1988} for a detailed discussion of constitutive models for polymeric fluids.

In this work we consider an incompressible viscoelastic model written in terms of the deformation gradient $\mathbb{F}$:
\begin{equation}
\left\{
\begin{aligned}
&\mathbf{u}_t
+(\mathbf{u}\cdot\nabla)\mathbf{u}
-\nu\Delta\mathbf{u}
+\nabla p
=
\nabla\cdot 
\left(
\mathbb{F}\mathbb{F}^{\top}
\right),\\
&\mathbb{F}_t
-(\nabla\mathbf{u})\mathbb{F}
+(\mathbf{u}\cdot\nabla)\mathbb{F}
=0,\\
&\nabla\cdot \mathbf{u}=0,
\end{aligned}
\right.
\label{eq:viscoelastic-model}
\end{equation}
where all the variables are defined on $\Omega\times(0,T)$, with $\Omega\subset\mathbb{R}^d$ being a bounded domain. The formulation is considered in a general spatial dimension
$d=2,3$. The proposed numerical framework will be developed in this general setting and can be directly applied to both two- and three-dimensional problems. The $\mathbf{u}=(u_1,\ldots,u_d)^{\top}$ is the velocity,  $p$ represents the pressure, and $\nu$ is the kinematic viscosity.

The incompressible viscoelastic fluid system \eqref{eq:viscoelastic-model} was introduced by Lin et al. \cite{Lin2005}. A number of theoretical results concerning existence,
regularity, and qualitative properties of solutions to this incompressible system have subsequently been established; see, for example, \cite{Chen2006,Lin2008,Zhao2010}. Related analytical studies have also been conducted for compressible viscoelastic systems; see, for example, \cite{Ishigaki2026}.  Nevertheless, a complete analytical understanding of the system remains difficult, especially for general initial data and nontrivial geometries. Numerical simulation therefore provides an important tool for investigating the dynamical behavior of incompressible viscoelastic flows.

A variety of numerical methods have been developed for viscoelastic flow problems. Finite-element and finite-volume approximations, together with different stabilization techniques, have been studied in~\cite{Chen2013,She2016,Tian2019} and the references therein. In particular, finite-volume methods are attractive for flow computations because of their local conservation property and their flexibility for complex geometries. OpenFOAM provides a convenient finite-volume framework for the numerical solution of incompressible flow problems, and an OpenFOAM-based finite-volume solver for an incompressible Oldroyd-B-type model was developed in~\cite{Tian2019}. However, the strong coupling between the velocity and deformation gradient, together with the incompressibility constraint and the nonlinear convective terms, still makes the construction of stable and efficient numerical schemes a challenging task.

An important structural property of system \eqref{eq:viscoelastic-model} is its energy-dissipation law in the absence of external forcing. Preserving this structure at the discrete
level is desirable, particularly for long-time numerical simulation. Various energy-stable approaches have been developed for dissipative systems. Projection and pressure-correction methods are widely used for incompressible flow equations \cite{Chorin1968,E1995,Guermond2006}. These methods advance the solution by first predicting the velocity and then projecting it onto the divergence-free space in order to enforce incompressibility. However, traditional projection methods may require particular treatment of the pressure boundary conditions and may introduce splitting errors near the boundary~\cite{E1995,Guermond2006}.

Another important class of energy-stable methods is based on auxiliary variables. The invariant energy quadratization (IEQ) approach \cite{Bo2022,Chen2024,Yang2016,Yang20171,Yang20172} reformulates the nonlinear energy into a quadratic form by introducing suitable auxiliary variables. The scalar auxiliary variable (SAV) approach \cite{Akrivis2019,Ji2024,Jiang2022,Li2020,Li2021,Lin2019,Shen2018,Shen2019,Wang2021} further reduces the number of auxiliary unknowns and provides an efficient framework for constructing linear energy stable schemes.

Although these approaches are effective in many applications, some difficulties remain. For auxiliary variable methods, the discrete energy is generally associated with a reformulated system, and the relation between the auxiliary variable and the original physical energy may require additional control. In addition, classical Lagrange multiplier formulations typically lead to a nonlinear scalar algebraic equation at each time step, and the selection of an appropriate real solution may not always be straightforward.

Recently, Doan et al.~\cite{Doan2025} proposed a dynamically regularized Lagrange multiplier (DRLM) method for the incompressible Navier--Stokes equations. The method introduces a regularization mechanism for the Lagrange multiplier and preserves an energy dissipation structure while retaining an efficient computational procedure. Wang et al.~\cite{Wang2026} subsequently applied the DRLM approach to incompressible magnetohydrodynamic equations and developed first and second order energy stable schemes. These developments motivate the application of the DRLM idea to incompressible viscoelastic systems, where the coupling between the velocity and the deformation gradient introduces an additional energy transfer
mechanism.

In this work, we extend the existing DRLM framework to the incompressible viscoelastic system~\eqref{eq:viscoelastic-model}. Starting from the original model and its energy dissipation law, we introduce an auxiliary variable $q$ together with a regularization parameter $\theta$, and reformulate the governing equations into an equivalent continuous DRLM system. This reformulation incorporates the energy evolution of the viscoelastic system and provides the basis for the subsequent development of a fully discrete finite volume scheme.

Based on the equivalent DRLM formulation, we derive a first order time discrete scheme that satisfies a modified energy dissipation law. The resulting scheme is decomposed into two linear subproblems and a scalar quadratic equation for the auxiliary variable at each time step. This structure avoids the direct solution of the fully coupled nonlinear system. The time discrete scheme is then discretized in space by the finite volume method. First order upwind approximations are employed for the convective terms, while central finite volume approximations are used for the remaining spatial operators. Under homogeneous velocity boundary conditions, the resulting fully discrete scheme is shown to preserve a discrete modified energy dissipation law. The complete method is formally first order accurate in time and first order consistent in space because of the use of first order upwind discretization for the convective terms.

The proposed scheme is implemented in OpenFOAM. Numerical experiments are carried out to assess the convergence behavior, discrete energy properties, and applicability to viscoelastic flow simulations. Spatial and temporal self-convergence tests are first performed in a three-dimensional cubic domain. The temporal results approach the expected first order convergence rate on sufficiently refined time step levels, while the spatial results exhibit higher observed convergence rates. The discrete modified energy law is then verified numerically, and the influence of the parameter $\theta$ on the auxiliary variable $q$ is investigated. The method is further applied to a two dimensional constriction expansion channel. Additional computations with different initial flow intensities illustrate the response of the velocity and deformation fields to changes in the initial flow strength.

The remainder of this paper is organized as follows. Section~2 introduces the equivalent continuous DRLM formulation and derives a first order time discrete scheme with a modified energy dissipation property. Section~3 presents the finite volume spatial discretization, establishes the fully discrete scheme, and analyzes its consistency and discrete energy stability. Section~4 provides numerical experiments on self-convergence, discrete energy stability, the influence of the
parameter $\theta$, and simulations in a two dimensional constriction expansion channel with different initial flow intensities. Finally, Section~5 concludes the paper.

\section{The DRLM formulation and time-discrete schemes}\label{section2}

We consider the incompressible viscoelastic system
\begin{equation}\label{continuousequations}
\begin{cases}
\nabla\cdot \mathbf{u}=0,\\
\partial_t \mathbf{u}+\nabla\cdot(\mathbf{u}\otimes \mathbf{u})+\nabla p
=
\nu\Delta \mathbf{u}+\nabla\cdot(\mathbb{FF}^{\mathrm T}),\\
\partial_t \mathbb{F}+\nabla\cdot(\mathbb{F}\otimes \mathbf{u})
=
\nabla \mathbf{u}\,\mathbb{F},
\end{cases}
\end{equation}
in the domain $\Omega\subset\mathbb R^d$ with $d=2,3$. 
Here $\mathbf u=(u_1,\ldots,u_d)^T$ is the velocity field,
$p$ is the pressure, and $\mathbb F\in\mathbb R^{d\times d}$
is the deformation gradient. The viscosity coefficient is denoted by $\nu>0.$ We impose the no-slip boundary condition $\mathbf{u}=\mathbf{0} \text{ on }\partial\Omega.$ For the deformation gradient, a natural zero normal gradient condition is used at solid boundaries, i.e., $\partial\mathbb{F}/\partial n=0$. Since $\nabla\cdot\mathbf{u}=0,$ we have $$\nabla\cdot(\mathbf{u}\otimes\mathbf{u})=(\mathbf{u}\cdot\nabla)\mathbf{u},$$ 
$$\nabla\cdot(\mathbb{F}\otimes\mathbf{u})=(\mathbf{u}\cdot\nabla)\mathbb{F}.$$

For any two functions $\mathbf u , \mathbf v \in (L^2(\Omega))^d $, denoted by $(\mathbf u , \mathbf v )$ the standard $L^2$ inner product of $\mathbf u$ and $\mathbf v$ on $\Omega$ and $\|\mathbf u\|_{L^2(\Omega)} = \sqrt{(\mathbf u, \mathbf u)}$ is the corresponding $L
^2$ norm of $\mathbf u$. The continuous energy is defined by
\begin{equation}\label{continuousenergy}
E(t)
=
\frac12\|\mathbf{u}(t)\|_{L^2(\Omega)}^2
+
\frac12\|\mathbb{F}(t)\|_{L^2(\Omega)}^2,
\end{equation}
where
$$
\|\mathbb{F}\|_{L^2(\Omega)}^2
=
\int_\Omega \mathbb{F}:\mathbb{F}\,dx.
$$
Taking the inner product of the momentum equation with $\mathbf{u}$
and the elastic tensor equation with $\mathbb{F},$
and using the incompressibility condition and the no-slip boundary condition, one obtains
$$
\frac{d}{dt}E(t)+\nu\|\nabla\mathbf{u}(t)\|_{L^2(\Omega)}^2=0.
$$
Hence,
$$
E(t)\leq E(0).
$$
It is clear that
\begin{align*}
	\frac{dE}{dt} &=\int_{\Omega}(\mathbf{u}\mathbf{u}_t+\mathbb{F}:\mathbb{F}_t)d\mathbf{x},
\end{align*}
and
\begin{align}\label{2.1}
	(\mathbf{u} \cdot \nabla \mathbb{F}, \mathbb{F}) = 0,
\end{align}
\begin{align}\label{2.2}
	(\mathbf{u} \cdot \nabla \mathbf{u}, \mathbf{u}) = 0,
\end{align}
\begin{align}\label{2.3}
(\nabla \cdot (\mathbb{F}\mathbb{F}^{\top}),\mathbf {u}) + (\nabla \mathbf {u} \mathbb {F} ,\mathbb {F}) = 0.
\end{align}

Following the DRLM framework introduced by Doan et al. \cite{Doan2025}, we introduce a scalar Lagrange multiplier  $q(t)$ to reformulate the governing system \eqref{continuousequations} and \eqref{continuousenergy}, it holds that:
\begin{equation}\label{2.4}
	\begin{cases}
		\nabla \cdot \mathbf{u}=0, \\
	\mathbf{u}_t+q\nabla\cdot(\mathbf u \otimes\mathbf{u})+\nabla p - \nu \Delta \mathbf{u} - q\nabla \cdot (\mathbb{F}\mathbb{F}^{\top})=0,\\
	\mathbb{F}_t + q\nabla\cdot(\mathbb F \otimes\mathbf{u}) = q\nabla \mathbf{u} \mathbb{F},\\
	\frac{dE}{dt}  = (\mathbf {u}_t + q \nabla\cdot(\mathbf u \otimes\mathbf{u})-q \nabla \cdot (\mathbb {F} \mathbb {F}^{\top}),\mathbf {u}) + (\mathbb {F}_t + q \nabla\cdot(\mathbb F \otimes\mathbf{u})- q (\nabla \mathbf {u} \mathbb {F}),\mathbb {F}).
	\end{cases}
\end{equation}
However, system (\ref{2.4}) is established for a prescribed constant scalar $q$. Therefore, it does not directly apply when $q$ varies with time. To ensure the uniqueness of $q$, we introduce a dynamic term $\theta \frac{dq^2}{dt} $ in (\ref{2.4}) as follows:
\begin{equation}\label{2.5}
	\begin{cases}
		\nabla \cdot \mathbf{u}=0, \\
	\mathbf{u}_t+q\nabla\cdot(\mathbf u \otimes\mathbf{u})+\nabla p - \nu \Delta \mathbf{u} - q\nabla \cdot (\mathbb{F}\mathbb{F}^{\top})=0,\\
	\mathbb{F}_t + q\nabla\cdot(\mathbb F \otimes\mathbf{u}) = q\nabla \mathbf{u} \mathbb{F},\\
	\frac{dE}{dt} + \theta\frac{dq^2}{dt}  = (\mathbf {u}_t + q \nabla\cdot(\mathbf u \otimes\mathbf{u})-q \nabla \cdot (\mathbb {F} \mathbb {F}^{\top}),\mathbf {u}) + (\mathbb {F}_t + q \nabla\cdot(\mathbb F \otimes\mathbf{u})- q (\nabla \mathbf {u} \mathbb {F}),\mathbb {F}).
	\end{cases}
\end{equation}
where $q{(0)}=1$ and $\theta > 0$ is regularization parameter. From \eqref{2.1}, \eqref{2.2}, \eqref{2.3} and (\ref{2.5}), we can prove that $q(t) = 1$ for all $t > 0$ at the continuous level. Therefore, the new system \eqref{2.5} is equivalent to the original viscoelastic system \eqref{continuousequations}. Different from the SAV approach, we perceive that the function $q$ as a Lagrange multiplier to enforce dissipation of the system \eqref{continuousequations}. Besides, in \eqref{2.5}, the parameter $\theta$ provides dynamic regularization for the Lagrange multiplier and plays an important role in determining its evolution at the discrete level.

\subsection{The first-order in time DRLM scheme}
\

Assume a uniform discretization of the time interval $[0,T]$:$0=t_0<t_1< \ldots < t_{N_t}=T $ with the time step size $\tau = T/N_t$. We then consider the time discretization of the DRLM system \eqref{2.5}.

Using the first-order backward Euler method for equations \eqref{2.5}, and with the explicit treatment of the nonlinear terms $\mathbf{u} \cdot \nabla \mathbf{u} $, $\nabla \mathbf{u} \mathbb{F}$, $\nabla \cdot (\mathbb{F}\mathbb{F}^{\top})$ and $\mathbf{u} \cdot \nabla \mathbb{F}$, for $0 \leq n \leq N_t-1$, we obtain the following first-order in time DRLM scheme:
\begin{equation}\label{conservation form}
	\begin{cases}
		\nabla \cdot \mathbf {u}^{n+1}=0,\\
\frac{\mathbf {u}^{n+1}-\mathbf {u}^n}{\tau}+q^{n+1}\nabla\cdot(\mathbf u^n \otimes\mathbf{u}^n)+\nabla p^{n+1} - \nu \Delta \mathbf {u}^{n+1} - q^{n+1}\nabla \cdot [\mathbb {F}^n (\mathbb {F}^{\top})^n]=0,\\
\frac{\mathbb {F}^{n+1}-\mathbb {F}^n}{\tau}+ q^{n+1}\nabla\cdot(\mathbb F^n \otimes\mathbf{u}^n)= q^{n+1}\nabla \mathbf {u}^n\mathbb {F}^n,\\
\frac{E^{n+1}-E^n}{\tau} + \theta \frac{(q^{n+1})^2-(q^n)^2}{\tau} = \left( \frac{\mathbf {u}^{n+1}-\mathbf {u}^n}{\tau}+ q^{n+1}\nabla\cdot(\mathbf u^n \otimes\mathbf{u}^n)-q^{n+1} \nabla \cdot [\mathbb {F}^n (\mathbb {F}^{\top})^n],\mathbf {u}^{n+1}\right ) \\+  \left( \frac{\mathbb {F}^{n+1}-\mathbb {F}^n}{\tau} + q^{n+1}\nabla\cdot(\mathbb F^n \otimes\mathbf{u}^n)- q^{n+1} (\nabla \mathbf {u}^n \mathbb {F}^n), \mathbb {F}^{n+1}\right ) ,	
	\end{cases}
\end{equation}
where $\mathbf{u}^{n+1}$ satisfies the homogeneous Dirichlet boundary conditions, $\mathbb{F}^{n+1}$ satisfies the zero-normal-gradient boundary conditions as $\mathbb{F}$. $\mathbf{u}^n$, $\mathbb{F}^{n}$, $p^n$, $q^n$ express the value of  $\mathbf{u}$, $\mathbb{F}$, $p$, $q$ at time $t_n$, respectively.

Following Yang and Ju \cite{Yang20171}, we decompose each of the unknown quantities, the velocity $\mathbf{u}^{n+1}$, the deformation gradient $\mathbb{F}^{n+1}$ and the pressure $p^{n+1}$, into the following forms:
\begin{equation}\label{2.7}
	\begin{cases}
		\mathbf {u}^{n+1} =\mathbf {u}_1^{n+1} + q^{n+1}\mathbf {u}_2^{n+1}, \\
	\mathbb {F}^{n+1} =\mathbb {F}_1^{n+1} + q^{n+1}\mathbb {F}_2^{n+1}, \\
	p^{n+1} = p_1^{n+1} + q^{n+1}p_2^{n+1}.	
	\end{cases}
\end{equation}
Substituting the equation \eqref{2.7} into the system \eqref{2.5}, we obtain:
\begin{equation}\label{2.8}
	\begin{cases}
		\nabla \cdot (\mathbf {u}_1^{n+1} + q^{n+1}\mathbf {u}_2^{n+1})=0,\\
\frac{\mathbf {u}_1^{n+1} + q^{n+1}\mathbf {u}_2^{n+1}-\mathbf {u}^n}{\tau}+q^{n+1}(\mathbf {u}^n \cdot \nabla \mathbf {u}^n)+\nabla (p_1^{n+1} + q^{n+1}p_2^{n+1}) - \nu \Delta (\mathbf {u}_1^{n+1} + q^{n+1}\mathbf {u}_2^{n+1}) \\- q^{n+1}\nabla \cdot [\mathbb {F}^n (\mathbb {F}^{\top})^n]=0,\\
\frac{\mathbb {F}_1^{n+1} + q^{n+1}\mathbb {F}_2^{n+1}-\mathbb {F}^n}{\tau}+ q^{n+1}(\mathbf {u}^n \cdot \nabla \mathbb {F}^n) = q^{n+1}\nabla \mathbf {u}^n\mathbb {F}^n,
	\end{cases}
\end{equation}
and 
\begin{equation}\label{big}
\begin{aligned}
&\frac{E(\mathbf {u}_1^{n+1} + q^{n+1}\mathbf {u}_2^{n+1}, \mathbb {F}_1^{n+1} + q^{n+1}\mathbb {F}_2^{n+1})-E^n}{\tau} + \theta \frac{(q^{n+1})^2-(q^n)^2}{\tau} \\
&= \left( \frac{\mathbf {u}_1^{n+1} + q^{n+1}\mathbf {u}_2^{n+1}-\mathbf {u}^n}{\tau}+ q^{n+1} (\mathbf {u}^n \cdot \nabla \mathbf {u}^n )-q^{n+1} \nabla \cdot [\mathbb {F}^n(\mathbb {F}^{\top})^n ] , \mathbf {u}_1^{n+1}
+ q^{n+1}\mathbf {u}_2^{n+1}\right ) \\
&+  \left( \frac{\mathbb {F}_1^{n+1} + q^{n+1}\mathbb {F}_2^{n+1}-\mathbb {F}^n}{\tau} + q^{n+1} (\mathbf {u}^n \cdot \nabla \mathbb {F}^n )- q^{n+1} (\nabla \mathbf {u}^n \mathbb {F}^n), \mathbb {F}_1^{n+1} + q^{n+1}\mathbb {F}_2^{n+1}\right ).	
\end{aligned}
\end{equation}
Then we split \eqref{2.8} into two systems of generalized equations:
\begin{equation}\label{s1}
	\begin{cases}
		\nabla \cdot \mathbf {u}_1^{n+1} = 0,\\
		\frac{\mathbf {u}_1^{n+1}-\mathbf {u}^n}{\tau}  + \nabla p_1^{n+1} - \nu \Delta \mathbf {u}_1^{n+1} = 0,\\
		\frac{\mathbb {F}_1^{n+1}-\mathbb {F}^n}{\tau} = 0,
	\end{cases}
\end{equation}
and
\begin{equation}\label{s2}
	\begin{cases}
		\nabla \cdot \mathbf {u}_2^{n+1} = 0,\\
		\frac{\mathbf {u}_2^{n+1}}{\tau} + \mathbf {u}^n \cdot \nabla \mathbf {u}^n + \nabla p_2^{n+1} - \nu \Delta \mathbf {u}_2^{n+1} - \nabla \cdot  [\mathbb {F}^n(\mathbb {F}^{\top})^n ] = 0 ,\\
		\frac{\mathbb {F}_2^{n+1}}{\tau} + \mathbf {u}^n\cdot \nabla \mathbb {F}^n = \nabla \mathbf {u}^n \mathbb {F}^n,	
	\end{cases}
\end{equation}
where $\mathbf{u}_1^{n+1}$, $\mathbf{u}_2^{n+1}$ satisfy the homogeneous Dirichlet boundary conditions.

It should be pointed out that the two systems \eqref{s1} and \eqref{s2} are linear, and each of the unknown quantities, $\mathbf{u}_1^{n+1}$, $\mathbf{u}_2^{n+1}$, $\mathbb{F}_1^{n+1}$, $\mathbb{F}_2^{n+1}$, $p_1^{n+1}$ and $p_2^{n+1}$, can be solved independently from $q^{n+1}$. Plugging them into Equation \eqref{big} yields a quadratic equation in $q^{n+1}$:
\begin{equation}\label{qe}
	A_{n+1} (q^{n+1})^2 + B_{n+1}q^{n+1} + C_{n+1} = 0,
\end{equation}
where
\begin{equation*}
	\begin{aligned}
		A_{n+1} &= \theta + \frac{1}{2} \| \mathbf {u}_2^{n+1}\| ^2 + \frac{1}{2} \| \mathbb {F}_2^{n+1}\| ^2 +  \nu \| \nabla \mathbf {u}_2^{n+1} \|^2,\\
			B_{n+1} &= -(\mathbf {u}_1^{n+1}-\mathbf {u}^n, \mathbf {u}_2^{n+1} ) - (\mathbb {F}_1^{n+1}-\mathbb {F}^n, \mathbb {F}_2^{n+1} ) - \tau (\mathbf {u}^{n}\cdot \nabla \mathbf{u}^n - \nabla \cdot   (\mathbb {F}^n(\mathbb {F}^{\top})^n ),\mathbf {u}_1^{n+1}) \\
&\quad- \tau (\mathbf{u}^n \cdot \nabla \mathbb{F} - \nabla \mathbf{u}^n\mathbb{F}^n ,  \mathbb {F}_1^{n+1} ),\\
			C_{n+1} &= -\frac{1}{2}\|\mathbf {u}_1^{n+1} - \mathbf {u}^{n}\|^2 - \frac{1}{2}\|\mathbb {F}_1^{n+1} - \mathbb {F}^{n}\|^2 - \theta (q^n)^2.\\
	\end{aligned}
\end{equation*}

It is clear that the coefficients $A_{n+1}>0$ and $C_{n+1}<0$ for any $\theta > 0$. Hence, the equation \eqref{qe}  admits a unique positive solution $q^{n+1}$ for any $\theta > 0$. Once $q^{n+1}$ is known, we can update $\mathbf{u}^{n+1}$, $\mathbb{F}^{n+1}$ and $p^{n+1}$ by using equation \eqref{2.7}, respectively.

\subsection{Time-discrete energy stability}

\

In this subsection, we will establish energy stability of the proposed first order DRLM scheme.

\begin{Theorem}\label{energy stability}
The first-order DRLM scheme \eqref{conservation form} is unconditionally stable in the sense that
\begin{equation}\label{energy stability2}
E(\mathbf{u}^{n+1},\mathbb{F}^{n+1}) + \theta [(q^{n+1})^2-1] \leq E(\mathbf{u}^{n},\mathbb{F}^{n}) + \theta [(q^{n})^2-1],\ n=0, 1, \ldots, N_t-1.
\end{equation}
\end{Theorem}
\begin{proof}
Taking the inner product of the momentum equation in \eqref{conservation form} with $\mathbf{u}^{n+1}$, and the deformation equation with $\mathbb{F}^{n+1}$ respectively, we have:
\begin{equation}\label{2.14}
	\left (\frac{\mathbf {u}^{n+1}-\mathbf {u}^n}{\tau}+q^{n+1}(\mathbf {u}^n \cdot \nabla \mathbf {u}^n) - q^{n+1}\nabla \cdot [\mathbb {F}^n (\mathbb {F}^n)^{\top}], \mathbf{u}^{n+1} \right)=(-\nabla p^{n+1} + \nu \Delta \mathbf {u}^{n+1}, \mathbf{u}^{n+1}),
\end{equation}
and
\begin{equation}\label{2.15}
	\left (\frac{\mathbb {F}^{n+1}-\mathbb {F}^n}{\tau}+ q^{n+1}(\mathbf {u}^n \cdot \nabla \mathbb {F}^n) - q^{n+1}\nabla \mathbf {u}^n\mathbb {F}^n, \mathbb{F}^{n+1}\right) = 0.
\end{equation}
Substituting Equation \eqref{2.14} and \eqref{2.15} into the last equation of \eqref{conservation form}, we get:
\begin{equation*}
	\begin{aligned}
		\frac{E^{n+1}-E^n}{\tau} + \theta \frac{(q^{n+1})^2-(q^n)^2}{\tau} &= (-\nabla p^{n+1} + \nu \Delta \mathbf {u}^{n+1}, \mathbf{u}^{n+1}) \\
		&=(-\nabla p^{n+1} , \mathbf{u}^{n+1}) + (\nu \Delta \mathbf {u}^{n+1}, \mathbf{u}^{n+1})\\
		&=-\nu \|\nabla \mathbf{u}^{n+1}\|^2 \leq 0
	\end{aligned}
\end{equation*}
Therefore, we get:
\begin{align*}
		E^{n+1} +\theta (q^{n+1})^2  \leq  E^n + \theta (q^{n})^2,
\end{align*}
which completes the proof of Theorem \ref{energy stability}.
\end{proof}

\begin{Remark}
	It follows from Theorem \ref{energy stability} that:
	\begin{align*}
		0 \leq E^{n}+\theta (q^{n})^2 \leq E^{n-1}+\theta (q^{n-1})^2 \leq \ldots \leq E^{0}+\theta (q^{0})^2 = E^0 + \theta.
\end{align*}
Thus, the discrete energy $\{E(\mathbf{u}^n, \mathbb{F}^n)\}$ is uniformly bounded for the first-order scheme \eqref{conservation form}.
\end{Remark}
\section{A Fully Discrete Finite Volume DRLM Scheme}\label{section3}

In this section, we present a cell-centered finite volume discretization of the time discrete DRLM system for the incompressible viscoelastic model. The formulation is consistent with the finite volume framework used in OpenFOAM. The velocity, pressure, and deformation gradient are stored at cell centers, while the mass flux is defined on cell faces. Although the derivation is presented using three dimensional notation for convenience, all formulations remain valid in two dimensions by setting the third component to zero and using the corresponding two dimensional mesh and differential operators.

\subsection{Fully Discrete Finite Volume Scheme.}
\

We now introduce the cell-centered finite volume mesh. Let $h_x=L_x/N_x, h_y=L_y/N_y, h_z=L_z/N_z.$ The grid points are
$x_i=ih_x, i=0,\ldots,N_x,$ $y_j=jh_y, j=0,\ldots,N_y,$ and $z_k=kh_z, k=0,\ldots,N_z.$ The control volume is defined by $
K_{i,j,k}
=
[x_{i-1},x_i]\times[y_{j-1},y_j]\times[z_{k-1},z_k],
$ where
$
i=1,\ldots,N_x,
j=1,\ldots,N_y,\
k=1,\ldots,N_z.
$
The cell center is
$$
(x_{i-\frac12},y_{j-\frac12},z_{k-\frac12})
=
\left(
\left(i-\frac12\right)h_x,
\left(j-\frac12\right)h_y,
\left(k-\frac12\right)h_z
\right),
$$
and the cell volume is
$
|K_{i,j,k}|=h_xh_yh_z.
$
Let $\mathcal{T}_h$ be the set of all control volumes. For $ K\in\mathcal{T}_h,$ we denote by $\partial K$ the set of all faces of $K.$ For a cell-centered scalar, vector, or tensor field $\psi_h$, the value at
the face $f$ is denoted by $\psi_f$. For the non-convective terms, the face
values are obtained by the central interpolation
\[
\psi_f=\frac12(\psi_K+\psi_L),
\]
where $K$ and $L$ are neighboring control volumes sharing the interior face
$f$. 
For a face $f\in\partial K,$ the outward area vector with respect to $K$ is denoted by $\mathbf{S}_{K,f}=|f|\mathbf{n}_{K,f}.$ The face flux is defined by $
\phi_{K,f}=\mathbf{u}_f\cdot \mathbf{S}_{K,f}.$

The discrete inner product for vector fields is
$$
(\mathbf{u},\mathbf{v})_h
=
\sum_{K\in\mathcal{T}_h}|K|\mathbf{u}_K\cdot\mathbf{v}_K,
$$
and the discrete inner product for tensor fields is
$$
(\mathbb{F},\mathbb{G})_h
=
\sum_{K\in\mathcal{T}_h}|K|\mathbb{F}_K:\mathbb{G}_K.
$$
The fully discrete energy is defined by
$$
E_h^n
=
\frac12\|\mathbf{u}_h^n\|_h^2
+
\frac12\|\mathbb{F}_h^n\|_h^2.
$$
The discrete divergence
\[
(\nabla_h\cdot\mathbf u_h^{n+1})_K
=
\frac1{|K|}
\sum_{f\in\partial K}
\phi_{K,f}^{n+1}=0 .
\]
The subscript $K$ denotes the value of a discrete operator in the control volume $K$, whereas the subscript $h$ in $(\cdot,\cdot)_h$ denotes the discrete global inner product over $\mathcal T_h$. The discrete gradient and tensor divergence are defined by
\[
(\nabla_h p_h)_K
=
\frac1{|K|}
\sum_{f\in\partial K}
p_f\mathbf S_{K,f},
\]
and
\[
(\nabla_h\cdot\mathbb A_h)_K
=
\frac1{|K|}
\sum_{f\in\partial K}
\mathbb A_f\mathbf S_{K,f}.
\]
The velocity gradient is approximated as
\[
(\nabla_h\mathbf u_h)_K
=
\frac1{|K|}
\sum_{f\in\partial K}
\mathbf u_f\otimes\mathbf S_{K,f}.
\]
The diffusion operator is discretized by
\[
(\Delta_h\mathbf v_h)_K
=
\frac1{|K|}
\sum_{f\in\partial K}
\frac{|f|}{d_f}
(\mathbf v_{K_f}-\mathbf v_K),
\]
where $K_f$ denotes the neighboring control volume sharing the face $f$ with $K$, and $d_f$ denotes the distance between the centers of $K$ and $K_f$. 
For the convection terms, a first-order upwind finite-volume scheme is used.
For an interior face $f=K|L$,
\[
\mathbf u_f^{n,up}
=
\begin{cases}
\mathbf u_K^n,&\phi_{K,f}^n\ge0,\\
\mathbf u_L^n,&\phi_{K,f}^n<0 .
\end{cases}
\]
Therefore,
\[
\left(\nabla_h\cdot(\mathbf u_h^n\otimes \mathbf u_h^n)\right)_K
=
\frac1{|K|}
\sum_{f\in\partial K}
\phi_{K,f}^n\mathbf u_f^{n,up}.
\]
Similarly,
\[
\mathbb F_f^{n,up}
=
\begin{cases}
\mathbb F_K^n,&\phi_{K,f}^n\ge0,\\
\mathbb F_L^n,&\phi_{K,f}^n<0 ,
\end{cases}
\]
and
\[
\left(\nabla_h\cdot(\mathbb F_h^n\otimes \mathbf u_h^n)\right)_K
=
\frac1{|K|}
\sum_{f\in\partial K}
\phi_{K,f}^n\mathbb F_f^{n,up}.
\]
For the elastic stress contribution,
\[
\left(
\nabla_h\cdot
[
\mathbb F_h^n(\mathbb F_h^n)^{\top}
]
\right)_K
=
\frac1{|K|}
\sum_{f\in\partial K}
[\mathbb F_h^n(\mathbb F_h^n)^{\top}]_f\mathbf S_{K,f}.
\]
Define
\[
\delta_\tau a^{n+1}
=
\frac{a^{n+1}-a^n}{\tau}.
\]

Given $(\mathbf u_h^n,\mathbb F_h^n,q^n)$, the fully discrete scheme of the system \eqref{conservation form} seeks
$(\mathbf u_h^{n+1},p_h^{n+1},\mathbb F_h^{n+1},q^{n+1})$ satisfying

\begin{subnumcases}{\label{eq:fully-discrete}}
\displaystyle
\frac1{|K|}
\sum_{f\in\partial K}
\phi_{K,f}^{n+1}=0,
&
\label{eq:fully-discrete-a}
\\[1mm]
\begin{aligned}
&
\frac{\mathbf u_K^{n+1}-\mathbf u_K^n}{\tau}
+
q^{n+1}\frac1{|K|}
\sum_{f\in\partial K}
\phi_{K,f}^n\mathbf u_f^{n,up}
+
\frac1{|K|}
\sum_{f\in\partial K}
p_f^{n+1}\mathbf S_{K,f}
\\
&\quad
-\nu\frac1{|K|}
\sum_{f\in\partial K}
\frac{|f|}{d_f}
(\mathbf u_{K_f}^{n+1}-\mathbf u_K^{n+1})
-q^{n+1}\frac1{|K|}
\sum_{f\in\partial K}
\mathbb [\mathbb F_h^n(\mathbb F_h^n)^{\top}]_f\mathbf S_{K,f}
=0,
\end{aligned}
&
\label{eq:fully-discrete-b}
\\[1mm]
\displaystyle
\frac{\mathbb F_K^{n+1}-\mathbb F_K^n}{\tau}
+
q^{n+1}
\frac1{|K|}
\sum_{f\in\partial K}
\phi_{K,f}^n\mathbb F_f^{n,up}
=
q^{n+1}
\frac1{|K|}
\sum_{f\in\partial K}
\mathbf u_f^n\otimes\mathbf S_{K,f}\mathbb F_K^n,
&
\label{eq:fully-discrete-c}
\\[1mm]
\begin{aligned}
&
\frac{E_h^{n+1}-E_h^n}{\tau}
+
\theta
\frac{(q^{n+1})^2-(q^n)^2}{\tau}
\\
&={}
\Big(
\frac{\mathbf u_K^{n+1}-\mathbf u_K^n}{\tau}
+
q^{n+1}\frac1{|K|}
\sum_{f\in\partial K}
\phi_{K,f}^n\mathbf u_f^{n,up}
-
q^{n+1}\frac1{|K|}
\sum_{f\in\partial K}
\mathbb [\mathbb F_h^n(\mathbb F_h^n)^{\top}]_f\mathbf S_{K,f},
\mathbf u_h^{n+1}
\Big)_h
\\
&+
\Big(
\frac{\mathbb F_K^{n+1}-\mathbb F_K^n}{\tau}+
q^{n+1}
\frac1{|K|}
\sum_{f\in\partial K}
\phi_{K,f}^n\mathbb F_f^{n,up}
-
q^{n+1}
\frac1{|K|}
\sum_{f\in\partial K}
\mathbf u_f^n\otimes\mathbf S_{K,f}\mathbb F_K^n,
\mathbb F_h^{n+1}
\Big)_h.
\end{aligned}
&
\label{eq:fully-discrete-d}
\end{subnumcases}

For interior faces, the face values and fluxes are evaluated by the finite-volume formulas introduced above, whereas on boundary faces they are determined according to the prescribed boundary conditions.

\subsection{Accuracy and discrete energy stability of DRLM scheme}
\

We first examine the consistency of the fully discrete scheme and then establish its discrete energy stability.
\subsubsection{Consistency of the fully discrete scheme}

Let $h=\max\{h_x,h_y,h_z\},$ and assume that the exact solution $(\mathbf u,p,\mathbb F,q)$ is sufficiently smooth on $\overline{\Omega}\times[0,T]$. The exact solution is evaluated at the cell centers and at the discrete time levels $t_n=n\tau$.

For a sufficiently smooth function $a(t)$, Taylor expansion at $t_{n+1}$
gives
\[
    \frac{a(t_{n+1})-a(t_n)}{\tau}
    =
    a_t(t_{n+1})+O(\tau).
\]
Hence,
\[
    \frac{\mathbf u_K^{n+1}-\mathbf u_K^n}{\tau}
    =
    \mathbf u_t(\mathbf x_K,t_{n+1})
    +O(\tau),
\]
and
\[
    \frac{\mathbb F_K^{n+1}-\mathbb F_K^n}{\tau}
    =
    \mathbb F_t(\mathbf x_K,t_{n+1})
    +O(\tau).
\]
Since several nonlinear terms in the scheme are evaluated explicitly at
$t_n$, these terms must also be compared with the corresponding continuous
terms at $t_{n+1}$. Using
\[
    \mathbf u^n
    =
    \mathbf u^{n+1}
    -\tau\mathbf u_t^{n+1}
    +O(\tau^2),
    \qquad
    \mathbb F^n
    =
    \mathbb F^{n+1}
    -\tau\mathbb F_t^{n+1}
    +O(\tau^2),
\]
we obtain, under the assumed regularity,
\[
    \nabla\cdot
    (\mathbf u^n\otimes\mathbf u^n)
    =
    \nabla\cdot
    (\mathbf u^{n+1}\otimes\mathbf u^{n+1})
    +O(\tau),
\]
\[
    \nabla\cdot
    (\mathbb F^n\otimes\mathbf u^n)
    =
    \nabla\cdot
    (\mathbb F^{n+1}\otimes\mathbf u^{n+1})
    +O(\tau),
\]
\[
    \nabla\cdot
    \left[
        \mathbb F^n(\mathbb F^n)^{\top}
    \right]
    =
    \nabla\cdot
    \left[
        \mathbb F^{n+1}(\mathbb F^{n+1})^{\top}
    \right]
    +O(\tau),
\]
and
\[
    (\nabla\mathbf u^n)\mathbb F^n
    =
    (\nabla\mathbf u^{n+1})\mathbb F^{n+1}
    +O(\tau).
\]
Therefore, the explicit treatment of the nonlinear terms also introduces
only an $O(\tau)$ temporal truncation error. Consequently, the temporal
discretization is first-order accurate.

For the spatial discretization, all non-convective terms are approximated
by central finite-volume formulas. On the uniform orthogonal Cartesian
mesh, the standard Taylor expansion yields
\[
    \frac{1}{|K|}
    \sum_{f\in\partial K}
    p_f\mathbf S_{K,f}
    =
    \nabla p(\mathbf x_K)
    +O(h^2),
\]
\[
    \frac{1}{|K|}
    \sum_{f\in\partial K}
    \left[
        \mathbb F_h(\mathbb F_h)^{\top}
    \right]_f
    \mathbf S_{K,f}
    =
    \nabla\cdot(\mathbb F\mathbb F^{\top})(\mathbf x_K)
    +O(h^2),
\]
\[
    \frac{1}{|K|}
    \sum_{f\in\partial K}
    \mathbf u_f\otimes\mathbf S_{K,f}
    =
    \nabla\mathbf u(\mathbf x_K)
    +O(h^2),
\]
and
\[
    \frac{1}{|K|}
    \sum_{f\in\partial K}
    \frac{|f|}{d_f}
    \left(
        \mathbf u_{K_f}-\mathbf u_K
    \right)
    =
    \Delta\mathbf u(\mathbf x_K)
    +O(h^2).
\]
The discrete divergence constraint similarly satisfies
\[
    \frac{1}{|K|}
    \sum_{f\in\partial K}
    \phi_{K,f}
    =
    \nabla\cdot\mathbf u(\mathbf x_K)
    +O(h^2).
\]
Therefore, the pressure gradient, elastic-stress divergence,
velocity gradient, viscous diffusion, and incompressibility constraint
are all second-order consistent in space.

The two convective terms are discretized by the first-order upwind scheme. Since the distance between the upwind cell center and the face center is
$O(h)$,
\[
    \mathbf u_f^{up}
    =
    \mathbf u(\mathbf x_f)+O(h),
    \qquad
    \mathbb F_f^{up}
    =
    \mathbb F(\mathbf x_f)+O(h).
\]
Consequently,
\[
    \frac{1}{|K|}
    \sum_{f\in\partial K}
    \phi_{K,f}\mathbf u_f^{up}
    =
    \nabla\cdot(\mathbf u\otimes\mathbf u)(\mathbf x_K)
    +O(h),
\]
and
\[
    \frac{1}{|K|}
    \sum_{f\in\partial K}
    \phi_{K,f}\mathbb F_f^{up}
    =
    \nabla\cdot(\mathbb F\otimes\mathbf u)(\mathbf x_K)
    +O(h).
\]
Hence, the first-order upwind approximation of the convective terms
determines the overall spatial accuracy.

From the above Taylor expansions, the temporal discretization introduces
an $O(\tau)$ truncation error. The central finite-volume approximations are
second-order accurate in space, while the upwind discretization of the two
convective terms is only first-order accurate. Hence, the local truncation
error of the fully discrete scheme is
\[
    \mathcal R^{n+1}=O(\tau+h).
\]
Therefore, the proposed scheme is first-order accurate in both time and space. This conclusion concerns the consistency of the fully discrete scheme.
The corresponding stability property will be established in the following
subsection.

\subsubsection{Discrete energy dissipation relation}
For the central finite-volume discretization introduced above, the discrete gradient and divergence satisfy
\[
    (\nabla_h p_h,\mathbf v_h)_h
    =
    -(p_h,\nabla_h\cdot\mathbf v_h)_h
\]
for discrete velocity fields satisfying the homogeneous boundary
condition. Define the discrete $H^1$-seminorm by
\[
\begin{aligned}
|\mathbf v_h|_{1,h}^2
={}&
\sum_{f=K|L\in\mathcal F_h^{\mathrm{int}}}
\frac{|f|}{d_f}
|\mathbf v_L-\mathbf v_K|^2
+
\sum_{\substack{f\subset\partial\Omega\\f\in\partial K}}
\frac{|f|}{d_{K,f}}
|\mathbf v_K|^2,
\end{aligned}
\]
where $d_f$ is the distance between the centers of the neighboring
cells $K$ and $L$, and $d_{K,f}$ is the distance from the center of
$K$ to the boundary face $f$. Under the homogeneous Dirichlet boundary
condition, we have 
\[
    (\Delta_h\mathbf v_h,\mathbf v_h)_h
    =
    -|\mathbf v_h|_{1,h}^2.
\]

\begin{Theorem}
The fully discrete DRLM finite volume scheme is unconditionally stable in the sense that
\[
    E_h^{n+1}
    +
    \theta\big[(q^{n+1})^2-1\big]
    \le
    E_h^n
    +
    \theta\big[(q^n)^2-1\big], n=0,\ldots,N_t-1.
\]
\end{Theorem}

\begin{proof}
From the discrete energy equation \eqref{eq:fully-discrete-d} and the discrete 
deformation gradient equation \eqref{eq:fully-discrete-c}, the second
inner product term on the right-hand side of
\eqref{eq:fully-discrete-d} vanishes. Hence,
\begin{align}
&
\frac{E_h^{n+1}-E_h^n}{\tau}
+
\theta
\frac{(q^{n+1})^2-(q^n)^2}{\tau}
\nonumber\\
={}&
\Bigg(
\frac{\mathbf u_h^{n+1}-\mathbf u_h^n}{\tau}
+
q^{n+1}\frac1{|K|}
\sum_{f\in\partial K}
\phi_{K,f}^{n}\mathbf u_f^{n,\mathrm{up}}
-
q^{n+1}\frac1{|K|}
\sum_{f\in\partial K}
\left[
\mathbb F_h^n(\mathbb F_h^n)^{\top}
\right]_f
\mathbf S_{K,f},
\mathbf u_h^{n+1}
\Bigg)_h .
\label{eq:energy-step1}
\end{align}
Then, using the momentum equation \eqref{eq:fully-discrete-b}, we obtain
\begin{align}
&
\frac{E_h^{n+1}-E_h^n}{\tau}
+
\theta
\frac{(q^{n+1})^2-(q^n)^2}{\tau}
=
-
(\nabla_h p_h^{n+1},\mathbf u_h^{n+1})_h
+
\nu
(\Delta_h\mathbf u_h^{n+1},\mathbf u_h^{n+1})_h.
\label{eq:energy-reduced}
\end{align}
By the discrete summation-by-parts relation, we obtain 
\[
\begin{aligned}
(\nabla_h p_h^{n+1},
\mathbf u_h^{n+1})_h
&=
-
(p_h^{n+1},
\nabla_h\cdot\mathbf u_h^{n+1})_h = 0,
\end{aligned}
\]
because the discrete incompressibility condition gives
$\nabla_h\cdot\mathbf u_h^{n+1}=0, $
and the boundary contribution vanishes, i.e.,
 $\mathbf u_h^{n+1}=0 \text{ on }\partial\Omega.$

We next consider the viscous term. For an interior face $f=K|L$, the
two neighboring cells give the contributions 
$\frac{|f|}{d_f}
    (\mathbf u_L^{n+1}-\mathbf u_K^{n+1})
    \cdot\mathbf u_K^{n+1}$ 
and 
$\frac{|f|}{d_f}
    (\mathbf u_K^{n+1}-\mathbf u_L^{n+1})
    \cdot\mathbf u_L^{n+1}.$
Their sum is 
 $ -
    \frac{|f|}{d_f}
    |\mathbf u_L^{n+1}-\mathbf u_K^{n+1}|^2.$ 
For a boundary face $f\subset\partial\Omega$, the homogeneous Dirichlet
condition gives $\mathbf u_f^{n+1}=0$, so that the corresponding
contribution is 
$ -
    \frac{|f|}{d_{K,f}}
    |\mathbf u_K^{n+1}|^2.$ 
Summing over all interior and boundary faces yields
\[
    (\Delta_h\mathbf u_h^{n+1},
    \mathbf u_h^{n+1})_h
    =
    -|\mathbf u_h^{n+1}|_{1,h}^2.
\]

Equation \eqref{eq:energy-reduced} therefore becomes
\[
    \frac{E_h^{n+1}-E_h^n}{\tau}
    +
    \theta
    \frac{(q^{n+1})^2-(q^n)^2}{\tau}
    +
    \nu
    |\mathbf u_h^{n+1}|_{1,h}^2
    =0.
\]
Equivalently,
\[
    E_h^{n+1}
    +
    \theta\big[(q^{n+1})^2-1\big]
    +
    \tau\nu
    |\mathbf u_h^{n+1}|_{1,h}^2
    =
    E_h^n
    +
    \theta\big[(q^n)^2-1\big].
\]
Since
 $\tau\nu
    |\mathbf u_h^{n+1}|_{1,h}^2
    \ge0,$ 
we finally obtain
\[
    E_h^{n+1}
    +
    \theta\big[(q^{n+1})^2-1\big]
    \le
    E_h^n
    +
    \theta\big[(q^n)^2-1\big].
\]
This completes the proof.
\end{proof}

\subsection{Solution procedure for the fully discrete scheme}
\

The linear decomposition of the first order DRLM scheme has been derived
in the temporal discretization in section 2. The spatial discretization of the
decomposed systems \eqref{s1} and \eqref{s2} follows directly from the fully discrete formulation
given above. At each time step, the first linear subproblem is solved for 
$\left(
\mathbf u_{1,h}^{n+1},
p_{1,h}^{n+1},
\mathbb F_{1,h}^{n+1}
\right),$ 
and the second linear subproblem is solved for 
$\left(
\mathbf u_{2,h}^{n+1},
p_{2,h}^{n+1},
\mathbb F_{2,h}^{n+1}
\right).$ 
The two subproblems have the same linear Stokes-type structure and differ only in their source terms.
Hence, the same solution procedure can be used for both systems. 
After the two subproblems have been solved, the scalar variable $q^{n+1}$
is determined from \eqref{qe}, with all continuous inner products replaced by the
corresponding discrete inner products defined above. Since all quantities
other than $q^{n+1}$ are known at this stage, only a scalar algebraic
equation needs to be solved. Finally, the numerical solution at $t_{n+1}$ is reconstructed from 
$\mathbf u_h^{n+1}
=
\mathbf u_{1,h}^{n+1}
+
q^{n+1}\mathbf u_{2,h}^{n+1},$ 
$p_h^{n+1}
=
p_{1,h}^{n+1}
+
q^{n+1}p_{2,h}^{n+1},$ 
and $\mathbb F_h^{n+1}
=
\mathbb F_{1,h}^{n+1}
+
q^{n+1}\mathbb F_{2,h}^{n+1}.$ 
Consequently, the coupled nonlinear problem at each time level is reduced
to two linear subproblems and one scalar equation. 

In the present implementation, the two subsystems are solved using the
pressure-velocity coupling procedure in OpenFOAM. The complete solution procedure for one time step is summarized below.

\medskip
\noindent
\textbf{Algorithm 1. Time stepping procedure for the fully discrete DRLM finite volume scheme.}

\smallskip
\noindent
\textbf{Input:}
$\mathbf u_h^n$, $p_h^n$, $\mathbb F_h^n$, and $q^n$.

\smallskip
\noindent
\textbf{Step 1.}
Apply the finite-volume discretization to the first linear subsystem
\eqref{s1} and solve for
\[
(\mathbf u_{1,h}^{n+1},
 p_{1,h}^{n+1},
 \mathbb F_{1,h}^{n+1}).
\]

\noindent
\textbf{Step 2.}
Apply the same finite-volume discretization to the second linear subsystem
\eqref{s2} and solve for
\[
(\mathbf u_{2,h}^{n+1},
 p_{2,h}^{n+1},
 \mathbb F_{2,h}^{n+1}).
\]

\noindent
\textbf{Step 3.}
Evaluate the discrete form of \eqref{qe} using the two
intermediate solutions and solve for $q^{n+1}$.

\noindent
\textbf{Step 4.}
Reconstruct
\[
(\mathbf u_h^{n+1},
 p_h^{n+1},
 \mathbb F_h^{n+1})
\]
from the linear decomposition.

\smallskip
\noindent
\textbf{Output:}
$\mathbf u_h^{n+1}$, $p_h^{n+1}$,
$\mathbb F_h^{n+1}$, and $q^{n+1}$.

 \section{Numerical experiments}\label{section4}

Numerical experiments are presented to examine the convergence behavior, discrete energy properties, and applicability of the fully discrete DRLM finite volume scheme. A three dimensional cubic domain is used for the spatial and temporal self-convergence tests and the numerical examination of the discrete energy relation. The influence of the regularization parameter $\theta$ is also investigated. Simulations of a two dimensional constriction expansion channel are performed to illustrate the application of the scheme to viscoelastic flow problems. Unless otherwise specified, $\theta=10$ is used.

\subsection{Self-convergence study of the fully discrete scheme}\label{sec:self-convergence}

\

We consider the three-dimensional unit cube $\Omega=(0,1)^3$. The initial velocity is prescribed as
\[
\mathbf u^0=
\begin{pmatrix}
\sin^2(\pi x)\sin(2\pi y)\sin(2\pi z)\\
-\sin(2\pi x)\sin^2(\pi y)\sin(2\pi z)\\
0
\end{pmatrix},
\]
which satisfies the incompressibility condition. The initial deformation gradient is $\mathbb F^0=\mathbb I,$ and the initial pressure field used in the numerical computation is $p^0=\sin(\pi x)\sin(\pi y)\sin(\pi z).$ The velocity satisfies the homogeneous no-slip condition, $\mathbf u=\mathbf 0 \text{ on } \partial\Omega,$  while a homogeneous zero-normal-gradient condition is imposed on the deformation gradient, $\frac{\partial \mathbb F}{\partial n}=0 \text{ on } \partial\Omega.$ $\nu=0.01.$

Since an exact solution is not available, the convergence behavior is examined by self-convergence between successive levels of refinement. For the pressure, which is determined only up to an additive constant, the volume-averaged mean is subtracted on each mesh before comparison. For a discrete variable $\psi_h$, with $\psi=\mathbf u,\mathbb F, p$, the spatial self-convergence difference is defined by
\[
D_h^\psi
=
\left\|
\psi_h-\mathcal R_{h/2\to h}\psi_{h/2}
\right\|_h,
\]
where $\mathcal R_{h/2\to h}$ denotes the restriction from the fine mesh
to the coarse mesh. For the nested uniform meshes considered here, the
restriction is performed by volume averaging. 
The observed convergence rate is calculated as
\[
r_\psi
=
\log_2
\left(
\frac{D_h^\psi}{D_{h/2}^\psi}
\right).
\]

\subsubsection{Spatial self-convergence}

For the spatial refinement test, we fix the time step $\tau=10^{-5}$ to ensure that the temporal discretization error does not interfere with the spatial convergence analysis. We set $T=10^{-3},$ and use the uniform meshes $N=8,\ 16,\ 32,\ 64,\ 128$  in each coordinate direction. The $L^2-$norm errors of various physical quantities (velocity $\mathbf u$, deformation gradient $\mathbb F$ and pressure $p$) are compared, as shown in
Table~\ref{tab:spatial-convergence}.

\begin{table}[htbp]
\centering
\caption{Spatial self-convergence results.}
\label{tab:spatial-convergence}
\begin{tabular}{c|ccc}
\hline
Mesh pair
& $D_h^u$ (order)
& $D_h^F$ (order)
& $D_h^p$ (order) \\
\hline
$8/16$
& $2.2028\times10^{-2}\;(1.965)$
& $1.6418\times10^{-4}\;(1.814)$
& $1.8240\times10^{-2}\;(0.889)$ \\

$16/32$
& $5.6417\times10^{-3}\;(2.004)$
& $4.6696\times10^{-5}\;(1.798)$
& $9.8523\times10^{-3}\;(1.745)$ \\

$32/64$
& $1.4069\times10^{-3}\;(2.035)$
& $1.3429\times10^{-5}\;(1.720)$
& $2.9394\times10^{-3}\;(1.902)$ \\

$64/128$
& $3.4324\times10^{-4}\;(-)$
& $4.0767\times10^{-6}\;(-)$
& $7.8649\times10^{-4}\;(-)$ \\
\hline
\end{tabular}
\end{table}

Table~\ref{tab:spatial-convergence} lists the spatial self-convergence differences and their convergence rates under different mesh pairs. The velocity exhibits an observed convergence rate close to two, while the deformation gradient shows a rate of approximately $1.7$--$1.8$. The pressure difference also approaches second-order behavior on the
finer meshes. These observed rates are higher than the formal first-order spatial consistency of the complete scheme. This is attributed to the smooth solution and the short integration interval considered here, for which the contributions from the centrally discretized terms remain significant.

\subsubsection{Temporal self-convergence}
For the temporal refinement test, the spatial mesh is fixed at $N=64$ to guarantee that the spatial discretization error does not contaminate the temporal convergence analysis. The final time is $T=0.1.$ The time steps are \[\tau=0.02,\ 0.01,\ 0.005,\ 0.0025,\ 0.00125,\ 0.000625.\] The temporal self-convergence difference is defined by $
D_\tau^\psi
=
\left\|
\psi_\tau(T)-\psi_{\tau/2}(T)
\right\|_h,$ 
with the same mean removal applied to the pressure. The observed
temporal rate is $
r_{\tau,\psi}
=
\log_2
\left(
\frac{D_\tau^\psi}{D_{\tau/2}^\psi}
\right). $
The numerical results are shown in
Table~\ref{tab:temporal-convergence}.

\begin{table}[htbp]
\centering
\caption{Temporal self-convergence results.}
\label{tab:temporal-convergence}
\begin{tabular}{c|ccc}
\hline
Time-step pair
& $D_\tau^u$ (order)
& $D_\tau^F$ (order)
& $D_\tau^p$ (order) \\
\hline
$0.02/0.01$
& $1.8913\times10^{-2}\;(1.688)$
& $1.9634\times10^{-2}\;(1.309)$
& $2.3653\times10^{-2}\;(1.295)$ \\

$0.01/0.005$
& $5.8705\times10^{-3}\;(0.028)$
& $7.9222\times10^{-3}\;(0.163)$
& $9.6383\times10^{-3}\;(0.723)$ \\

$0.005/0.0025$
& $5.7571\times10^{-3}\;(1.796)$
& $7.0782\times10^{-3}\;(1.528)$
& $5.8382\times10^{-3}\;(1.319)$ \\

$0.0025/0.00125$
& $1.6575\times10^{-3}\;(1.212)$
& $2.4554\times10^{-3}\;(1.119)$
& $2.3403\times10^{-3}\;(1.003)$ \\

$0.00125/0.000625$
& $7.1544\times10^{-4}\;(-)$
& $1.1306\times10^{-3}\;(-)$
& $1.1681\times10^{-3}\;(-)$ \\
\hline
\end{tabular}
\end{table}

It can be observed from Table~\ref{tab:temporal-convergence} that  the self-convergence differences decrease overall as the time step $\tau$ is refined. Some pre-asymptotic variation is observed for the relatively coarse time steps. On the finest levels, the observed rates approach one for all three variables. In particular, the last available rates are approximately $1.21$, $1.12$, and $1.00$ for $\mathbf u$, $\mathbb F$, and $p$, respectively. These results are consistent with the first-order temporal accuracy of the proposed time discretization.

\subsection{Discrete energy relation and the influence of $\theta$}

\

The same computational domain, initial conditions, and boundary conditions as those in Section~\ref{sec:self-convergence} are used in this test. The spatial mesh is fixed at $N=32$, and the time step and final time are chosen as $\tau=10^{-5},T=1.$ We first examine the discrete energy stability of the fully discrete scheme and then investigate the influence of the auxiliary parameter $\theta$.

Denote the modified discrete energy $\widetilde E_h^n
=
E_h^n+\theta\big[(q^n)^2-1\big].$ 
According to the discrete energy law established in the previous
section,
\[
\widetilde E_h^{n+1}
-
\widetilde E_h^n
+
\tau\nu
    |\mathbf u_h^{n+1}|_{1,h}^2
=0,
\]
where $|\mathbf u_h^{n+1}|_{1,h}^2\geq0$ denotes the discrete viscous dissipation. Therefore, $\widetilde E_h^{n+1} \leq \widetilde E_h^n.$

\begin{figure}[htbp]
\centering
\includegraphics[width=0.72\textwidth]{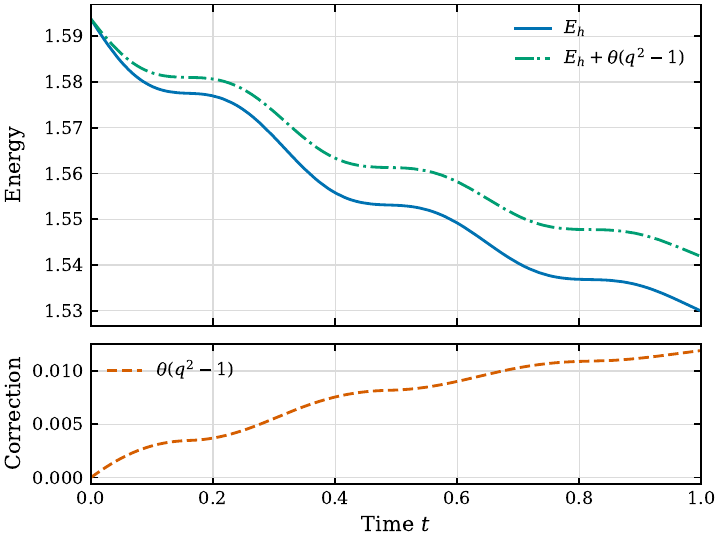}
\caption{Evolution of the discrete energy components for $\theta=10$.}
\label{fig:energy-components-theta10}
\end{figure}

Figure~\ref{fig:energy-components-theta10} shows the evolution of the physical energy $E_h$, the auxiliary contribution $\theta(q^2-1)$, and the modified energy $\widetilde E_h$.
The modified energy decreases monotonically throughout the computation, gradually decreasing from an initial value of $1.595$ at $t=0$ to approximately $1.542$ at $t=1.0$. This monotonic decay behavior demonstrates that the modified energy maintains stable dissipation, which is consistent with the physical mechanism of energy dissipation in the system.

\begin{figure}[htbp]
\centering
\includegraphics[width=0.72\textwidth]{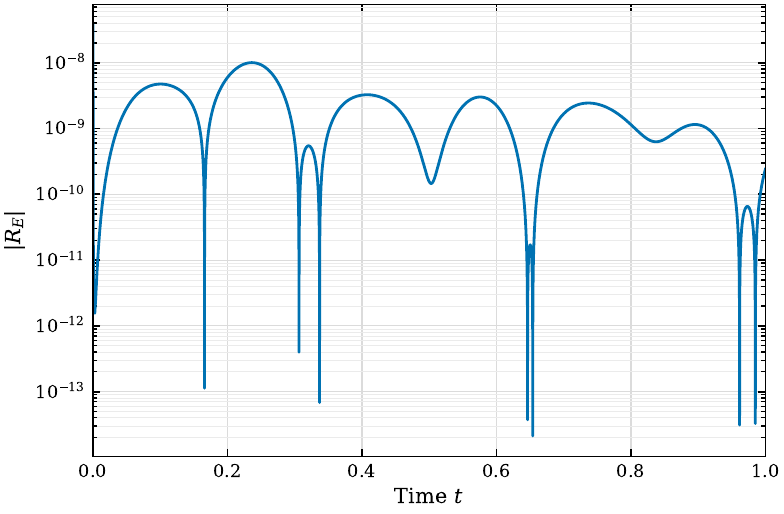}
\caption{Residual of the discrete energy identity for $\theta=10$.}
\label{fig:energy-residual-theta10}
\end{figure}

To further examine the discrete energy balance, we compute the residual of the discrete energy identity at every time step. As shown in Figure~\ref{fig:energy-residual-theta10}, the residual remains very small over the entire time interval. Here the residual of the discrete energy identity is
\[R_E^{n+1}=\widetilde E_h^{n+1}-\widetilde E_h^n+\tau\nu |\mathbf u_h^{n+1}|_{1,h}^2.\]
For an exact realization of the fully discrete energy law, $R_E^{n+1}=0$. Its maximum value is $\max_n |R_E^n|=3.735\times10^{-8}.$ The residual of the scalar quadratic equation for $q$ is also of the order of machine precision. These results confirm that the discrete energy identity is
accurately reproduced by the fully discrete implementation.

\begin{figure}[htbp]
\centering
\includegraphics[width=0.72\textwidth]{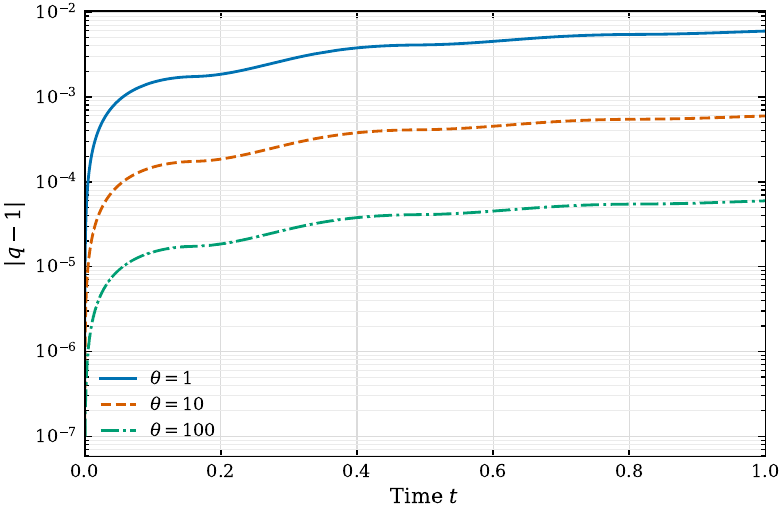}
\caption{Evolution of $|q(t)-1|$ for different values of $\theta$.}
\label{fig:q-deviation-theta}
\end{figure}

We next investigate the influence of the parameter $\theta$. The computations are repeated with $\theta=1,\ 10,\ 100,$ while all other numerical parameters remain unchanged.
Figure~\ref{fig:q-deviation-theta} presents the evolution of $|q(t)-1|$ for the three values of $\theta$. In all cases, $q$ remains close to unity during the entire computation. Increasing $\theta$ significantly reduces the deviation of $q$ from one.

\begin{table}[htbp]
\centering
\caption{Effect of $\theta$ on the auxiliary variable and the discrete energy.}
\label{tab:theta-effect}
\begin{tabular}{c|ccccc}
\hline
$\theta$
& $q(1)$
& $|q(1)-1|$
& $E_h(1)$
& $\widetilde E_h(1)$
& $\max |R_E|$ \\
\hline
1
& 1.0059652
& $5.9652\times10^{-3}$
& 1.529799759
& 1.5417658
& $3.735\times10^{-8}$ \\

10
& 1.0005962
& $5.9620\times10^{-4}$
& 1.529913671
& 1.5418421
& $3.735\times10^{-8}$ \\

100
& 1.0000596
& $5.9600\times10^{-5}$
& 1.529925207
& 1.5418499
& $3.735\times10^{-8}$ \\
\hline
\end{tabular}
\end{table}

The results at the final time $T=1$ are summarized in Table~\ref{tab:theta-effect}. It can be observed that increasing $\theta$ by one order of magnitude reduces the final deviation $|q(1)-1|$ by approximately one order of magnitude. Meanwhile, the physical energy and the modified energy remain nearly unchanged.

The numerical solution also becomes progressively less sensitive to further increases in $\theta$. At the final time, $\left\|\mathbf u^{(1)}-\mathbf u^{(10)}\right\|_h = 1.9855\times10^{-3},\ \left\|\mathbb F^{(1)}-\mathbb F^{(10)}\right\|_h = 7.9156\times10^{-3},$ whereas $\left\|\mathbf u^{(10)}-\mathbf u^{(100)}\right\|_h = 1.8946\times10^{-4},
\  \left\|\mathbb F^{(10)}-\mathbb F^{(100)}\right\|_h = 7.9366\times10^{-4}.$ Here, $\mathbf u^{(\theta)}$ and $\mathbb F^{(\theta)}$ denote the numerical solutions obtained with the parameter value $\theta$.  Thus, increasing $\theta$ drives the auxiliary variable closer to its ideal value $q=1$, while the influence of further increases in $\theta$ on the numerical solution becomes progressively smaller. Based on these observations, $\theta=10$ is adopted in the subsequent numerical experiments unless otherwise stated.

\subsection{Two dimensional flow in a constriction expansion channel}\label{2Dexample}
\

We consider two dimensional flow in a constriction expansion channel to further examine the performance of the proposed scheme in a nonuniform geometry. The computational domain has length $10$ and height $1$, with a smooth constriction located around $x=5$. A uniform computational mesh with $100\times50$ cells is used in the $x$- and $y$-directions. The domain is extruded by a thickness of $0.1$ in the $z$-direction with one cell, and the front and back boundaries are treated as two-dimensional boundaries.

\begin{figure}[htbp]
\centering
\includegraphics[width=0.85\textwidth]
{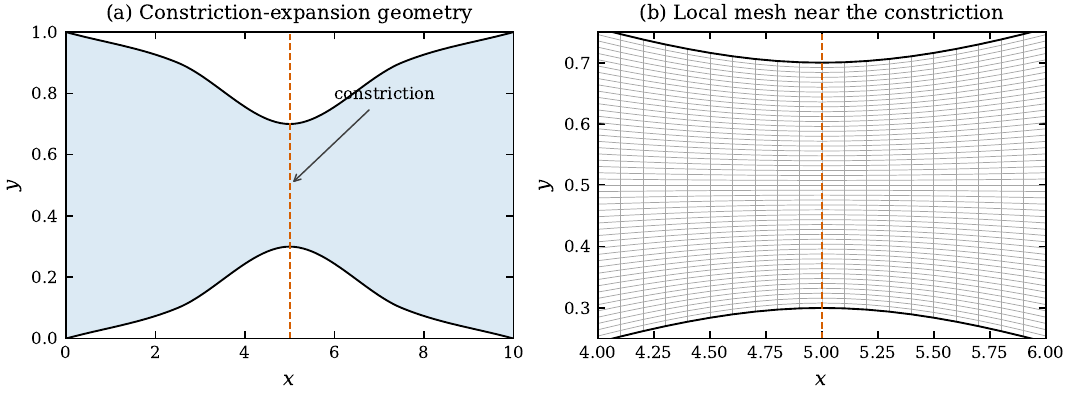}
\caption{Computational geometry and mesh of the two dimensional constriction expansion channel.}
\label{fig:43-geometry-mesh}
\end{figure}

The numerical parameters are chosen as $\nu=0.01,\ \theta=10,\ \tau=10^{-3},\ T=1.$ 
The initial velocity field is prescribed by
\[
u_x^0
=
\sin^2\left(\frac{\pi x}{10}\right)
\sin^2(\pi y)
e^{-0.2(x-5)^2},
\]
\[
u_y^0
=
-\frac12
\sin\left(\frac{2\pi x}{10}\right)
\sin^2(\pi y)
e^{-0.2(x-5)^2}.
\]
It should be noted that this initial velocity field is not exactly divergence-free. During the first projection step, the velocity is corrected to satisfy the discrete incompressibility constraint. The initial deformation gradient and pressure are given by $\mathbb F^0=\mathbb I,\ p^0=0.$  The homogeneous velocity condition $\mathbf u=\mathbf 0 $ is imposed on all physical boundaries. For the deformation gradient, the homogeneous zero-normal-gradient condition $\frac{\partial\mathbb F}{\partial n}=0$ is employed. The pressure is fixed to zero on the designated outlet patch and satisfies a homogeneous zero-normal-gradient condition on the remaining physical boundaries. The computational geometry and mesh are shown in Figure~\ref{fig:43-geometry-mesh}.

\begin{figure}[htbp]
\centering
\includegraphics[width=0.90\textwidth]
{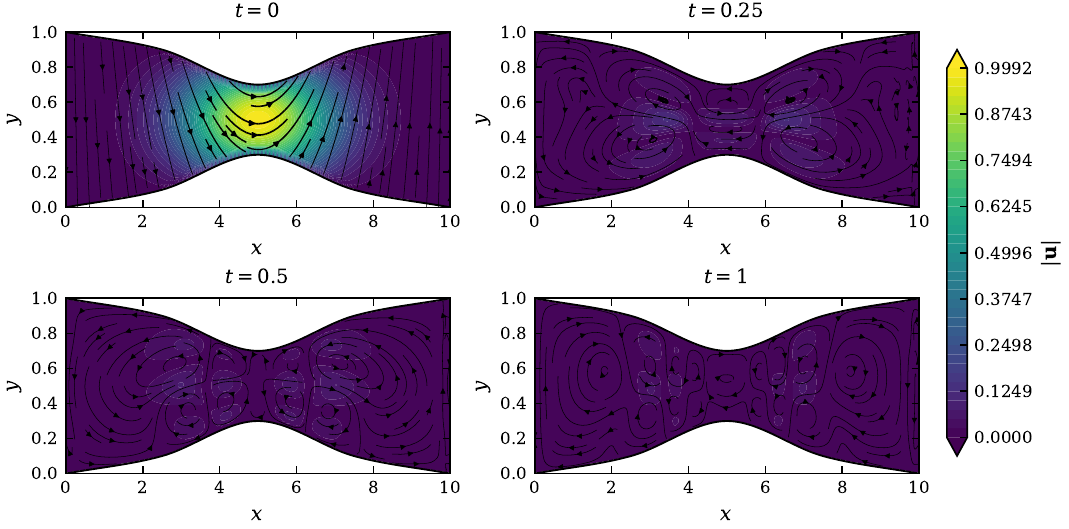}
\caption{Evolution of the velocity magnitude and streamlines at
representative times.}
\label{fig:43-velocity}
\end{figure}

Figure~\ref{fig:43-velocity} shows the evolution of the velocity magnitude together with the streamlines at $t=0$, $0.25$, $0.5$, and $1$. The initial velocity is concentrated near the constricted region. As the flow evolves, the velocity magnitude gradually decreases under the combined action of viscous dissipation and the coupling with the deformation gradient. The geometric constriction modifies the local flow structure, while the overall velocity field remains smooth throughout the computation. At the final time, $\|\mathbf u(T)\|_h=1.06685\times10^{-2}.$

\begin{figure}[htbp]
\centering
\includegraphics[width=0.90\textwidth]
{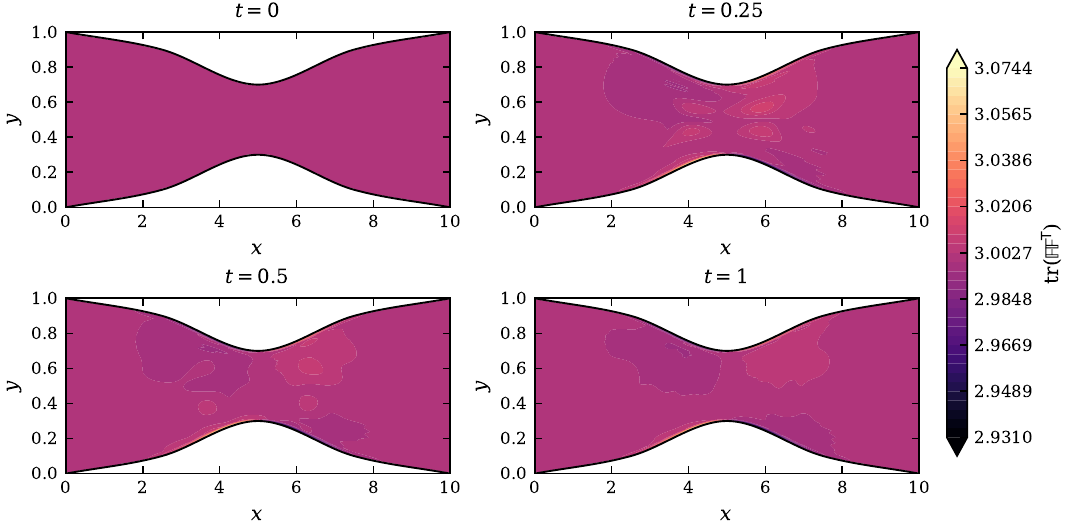}
\caption{Evolution of
$\operatorname{tr}(\mathbb F\mathbb F^{\top})$
at representative times.}
\label{fig:43-deformation}
\end{figure}

To characterize the deformation of the elastic configuration, we consider $\operatorname{tr}\left(\mathbb F\mathbb F^{\top}\right).$ Its evolution is shown in Figure~\ref{fig:43-deformation}. The deformation is localized mainly around the region affected by the initial flow and the constriction. The deformation gradient remains bounded during the entire computation; the maximum Frobenius norm among the stored solution fields is $\max_K\|\mathbb F_K\|_F=1.75341.$ At $T=1$, $\|\mathbb F-\mathbb I\|_h=1.21284\times10^{-2},$ indicating that the deformation gradually relaxes toward the reference configuration.

\begin{figure}[htbp]
\centering
\includegraphics[width=0.70\textwidth]
{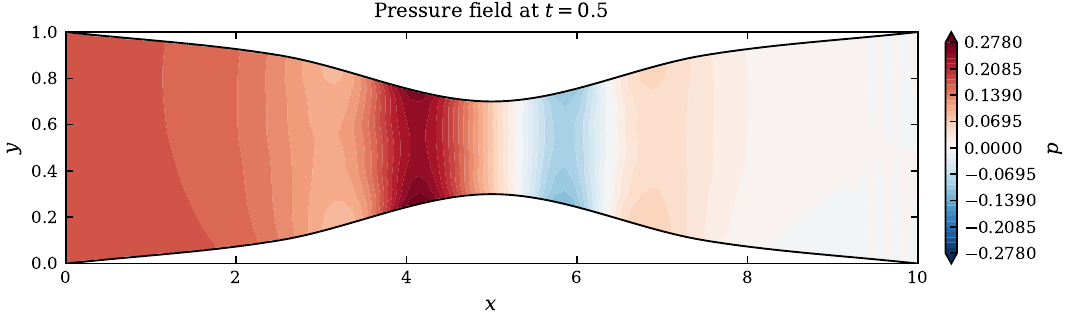}
\caption{Pressure distribution at $t=0.5$.}
\label{fig:43-pressure}
\end{figure}

The pressure distribution at $t=0.5$ is presented in Figure~\ref{fig:43-pressure}. The pressure adjusts spatially to enforce the incompressibility constraint and reflects the influence of the constricted geometry on the instantaneous flow field.

\begin{figure}[htbp]
\centering
\includegraphics[width=0.75\textwidth]
{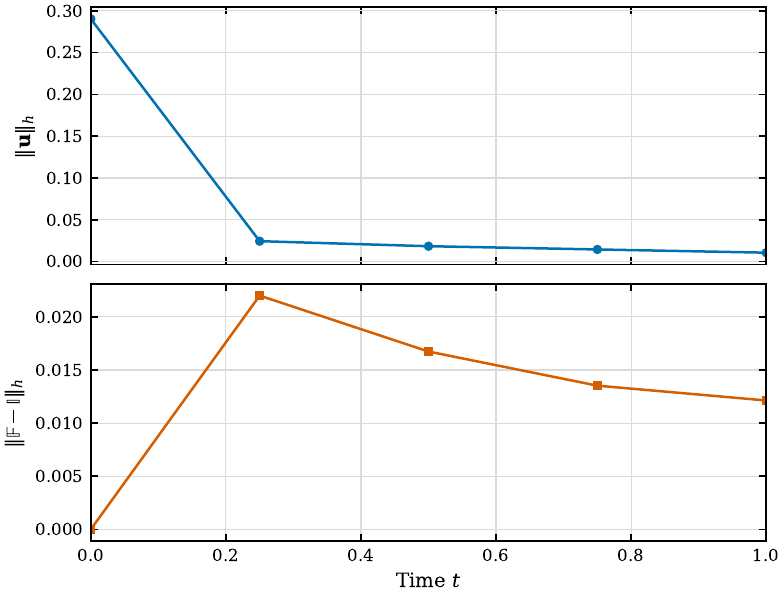}
\caption{Evolution of $\|\mathbf u\|_h$ and
$\|\mathbb F-\mathbb I\|_h$.}
\label{fig:43-norms}
\end{figure}

Figure~\ref{fig:43-norms} gives the time evolution of $\|\mathbf u(t)\|_h\text{ and }\|\mathbb F(t)-\mathbb I\|_h.$ The velocity norm decreases rapidly during the evolution. The deformation gradient exhibits an initial transient response associated with the start-up adjustment and then decreases gradually, indicating relaxation toward the equilibrium state.

The auxiliary variable also remains close to its ideal value throughout the simulation. In particular, $q(T)=1.0020334,\ \max_{0\leq t\leq T}|q(t)-1|=2.0391\times10^{-3}.$ A small increase of the modified energy is observed during the first pressure-projection step. The maximum energy-identity residual, $1.6708\times10^{-4},$ also occurs at this initial step. After this initial adjustment, the modified energy decreases monotonically for the remainder of the computation. No instability, unbounded deformation, or collapse of the
auxiliary variable is observed. These results demonstrate that the proposed method remains robust for the present constriction expansion geometry.

\subsection{Effect of the initial flow intensity}
\ 

We next investigate the influence of the initial flow intensity while keeping the computational geometry and all numerical parameters unchanged as those in Section~\ref{2Dexample}. The initial velocity introduced in the previous subsection is scaled by a positive parameter $A$,
\[
\mathbf u_A^0
=
A\mathbf u^0,
\]
with $A=0.5,1,2.$ The case $A=1$ corresponds to the computation in Section~\ref{2Dexample}. Since the velocity boundary condition remains homogeneous for all three cases, the same boundary setting is retained.

\begin{figure}[htbp]
\centering
\includegraphics[width=0.75\textwidth]
{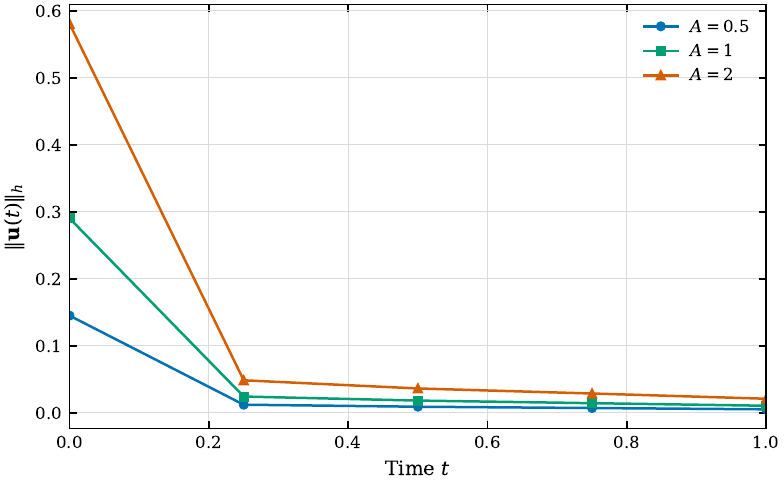}
\caption{Evolution of $\|\mathbf u(t)\|_h$ for different initial
flow intensities.}
\label{fig:44-unorm}
\end{figure}

\begin{figure}[htbp]
\centering
\includegraphics[width=0.75\textwidth]
{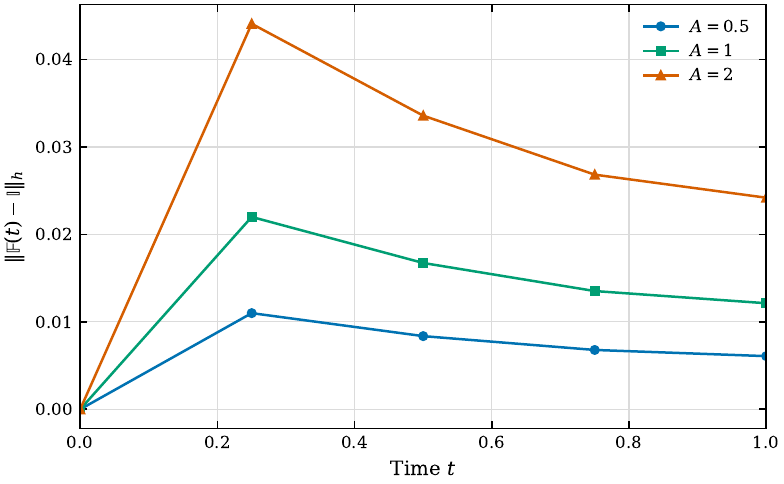}
\caption{Evolution of $\|\mathbb F(t)-\mathbb I\|_h$ for
different initial flow intensities.}
\label{fig:44-fnorm}
\end{figure}

\begin{figure}[htbp]
\centering
\includegraphics[width=0.90\textwidth]
{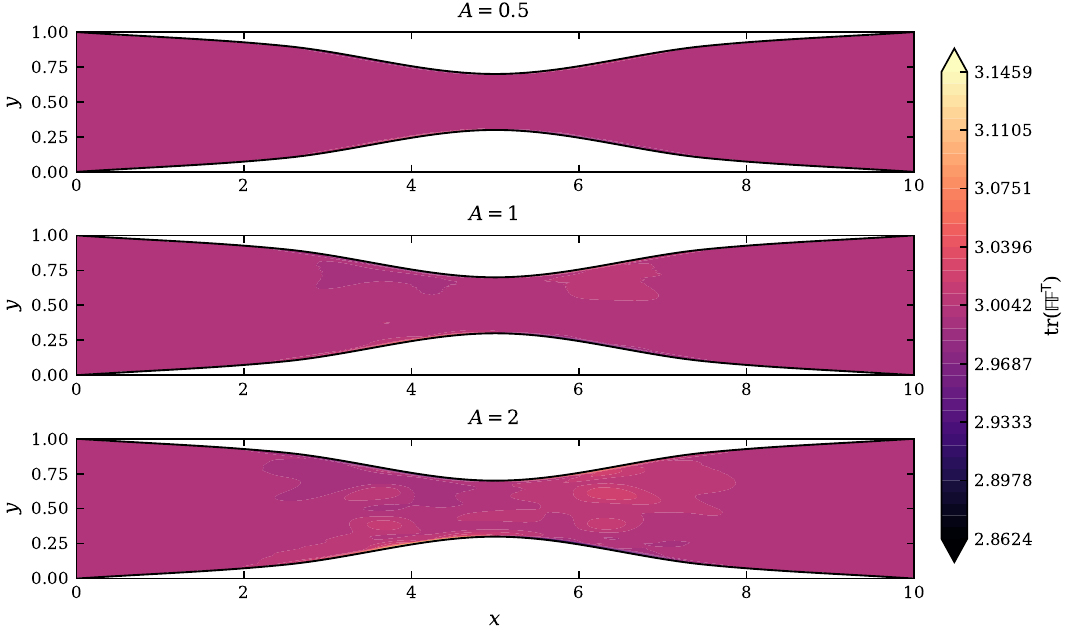}
\caption{Distribution of
$\operatorname{tr}(\mathbb F\mathbb F^{\top})$ at $t=0.5$ for
different values of $A$.}
\label{fig:44-elastic}
\end{figure}

Figure~\ref{fig:44-unorm} shows the evolution of the discrete velocity norm for the three values of $A$. Increasing the initial flow intensity produces a nearly proportional increase in the velocity magnitude. At the final time,
\[
\|\mathbf u(T)\|_h
=
5.36147\times10^{-3},
\quad
1.06685\times10^{-2},
\quad
2.11324\times10^{-2}
\]
for $A=0.5,1,2$, respectively. A similar behavior is observed for the deformation gradient. As shown in Figure~\ref{fig:44-fnorm},
\[
\|\mathbb F(T)-\mathbb I\|_h
=
6.08091\times10^{-3},
\quad
1.21284\times10^{-2},
\quad
2.41955\times10^{-2},
\]
for $A=0.5,1,2$, respectively. Thus, over the range considered here, the magnitude of the deformation response is approximately proportional to the imposed initial velocity amplitude. The spatial distributions of $\operatorname{tr}\left(\mathbb F\mathbb F^{\top}\right)$ at $t=0.5$ are compared in Figure~\ref{fig:44-elastic}. A stronger initial flow produces a correspondingly stronger deformation in the constricted region. The maximum values over the computations are $3.036060,3.074447,3.157862$ for $A=0.5,1,2$, respectively. Therefore, increasing the initial flow intensity enhances the elastic deformation while preserving the same qualitative spatial structure. The main numerical quantities are summarized in Table~\ref{tab:44-summary}.

\begin{table}[htbp]
\centering
\small
\caption{Effect of the initial flow intensity.}
\label{tab:44-summary}
\begin{tabular}{c|ccccc}
\hline
$A$
& $\max|q-1|$
& $\|\mathbf{u}(T)\|_h$
& $\|\mathbb{F}(T)-\mathbb{I}\|_h$
& $\max\operatorname{tr}(\mathbb{F}\mathbb{F}^{\top})$
& $\max|R_E|$ \\
\hline
0.5
& $5.1020\times10^{-4}$
& $5.36147\times10^{-3}$
& $6.08091\times10^{-3}$
& 3.036060
& $4.17595\times10^{-5}$ \\

1
& $2.0391\times10^{-3}$
& $1.06685\times10^{-2}$
& $1.21284\times10^{-2}$
& 3.074447
& $1.67083\times10^{-4}$ \\

2
& $8.1316\times10^{-3}$
& $2.11324\times10^{-2}$
& $2.41955\times10^{-2}$
& 3.157862
& $6.68607\times10^{-4}$ \\
\hline
\end{tabular}
\end{table}

\begin{figure}[htbp]
\centering
\includegraphics[width=0.75\textwidth]
{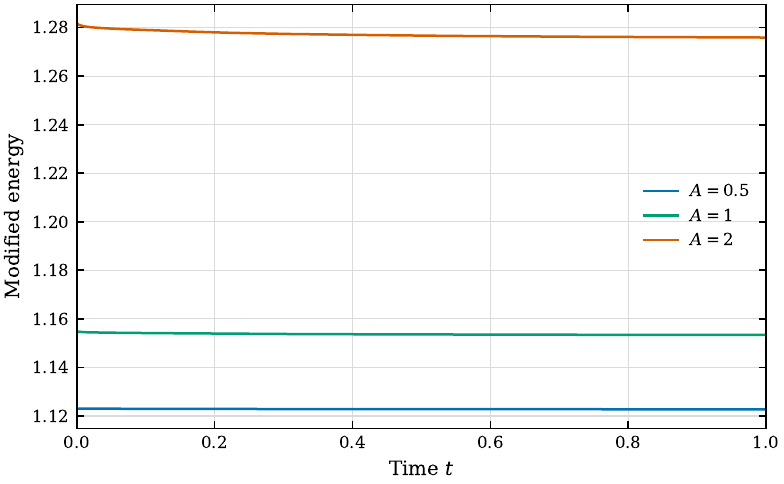}
\caption{Evolution of the modified discrete energy for different
values of $A$.}
\label{fig:44-energy}
\end{figure}

The auxiliary variable remains close to unity in all three cases and no numerical instability is observed. The initial pressure projection adjustment becomes larger as $A$ increases, and the associated maximum energy residual increases approximately with the square of the initial velocity amplitude. After this initial adjustment, however, the
modified energy decreases monotonically for all three values of $A$, as shown in Figure~\ref{fig:44-energy}.

Overall, increasing the initial flow intensity leads to a nearly proportional enhancement of both the velocity and deformation responses, accompanied by a moderate increase in the maximum value of $\operatorname{tr}(\mathbb F\mathbb F^{\top})$. The calculations remain stable over the tested range of $A$, indicating that the proposed scheme can robustly capture the coupled evolution of the velocity and deformation gradient fields under different initial flow intensities.

\section{Conclusions}

In this work, the dynamically regularized Lagrange multiplier (DRLM) framework is extended to an incompressible viscoelastic fluid model formulated in terms of the deformation gradient. The first order DRLM time discretization leads to two linear subproblems together with a scalar equation for the auxiliary variable, providing a decoupled solution procedure for computing the velocity, pressure, and deformation gradient at each time step. The spatial discretization is constructed within the finite volume framework, with first order upwind approximations for the convective
terms and central approximations for the remaining spatial operators.

The energy dissipation structure is established at three levels. First, the continuous viscoelastic model satisfies the corresponding energy law. This structure is then preserved by the first-order time discrete DRLM scheme, for which a modified energy dissipation law is derived. Finally, after the finite volume spatial discretization, the fully discrete scheme is shown to satisfy a discrete energy dissipation law under the homogeneous velocity boundary condition. Therefore, the proposed discretization retains the essential energy
structure of the original system from the continuous formulation to the fully discrete numerical scheme. 

The numerical experiments support these theoretical results. The three dimensional self-convergence test exhibits approximately first order temporal convergence on the finer time step levels. The spatial self-convergence results show nearly second order behavior for the velocity and pressure, while the observed rates for the deformation gradient are approximately between $1.7$ and $1.8$ on the finer mesh levels. The discrete energy identity is also verified numerically, with the energy residual remaining small in magnitude in the reported computations. The parameter study shows that increasing $\theta$ drives the auxiliary variable $q$ closer to unity, while the computed physical fields become progressively less sensitive to further increases in $\theta$. The method was further applied to a two dimensional constriction expansion channel with nonuniform geometry. The computation remained stable, the deformation gradient remained bounded, and the auxiliary variable stayed close to unity. Additional calculations with different initial flow intensities showed that stronger initial flow produces a correspondingly stronger velocity and deformation response, while the numerical scheme remained stable over the tested range. These results indicate that the proposed finite volume DRLM formulation provides a stable and practical framework for the numerical simulation of incompressible viscoelastic flows.

Future work will focus on extending the method to more general boundary conditions and more demanding viscoelastic flow regimes, as well as investigating higher order spatial and temporal discretizations while retaining the discrete energy structure.

\section*{Acknowledgements}

This work was partially supported by National Key R $\&$ D Program of China (No. 2021YFA1002900). Yong Wang was partially supported by Guangzhou City Basic and Applied Basic Research Fund (No. 2024A04J6336). Changjuan Zhang was partially supported by the NSF of China (No. 12101251) and the Youth S$\&$T Talent Support Programme of GDSTA (No. SKXRC2026791).

\bigskip

{\bf Data Availability:} No data was used for the research described in the article.

\bigskip

{\bf Conflict of Interest:} The authors declare that they have no conflict of interest.

\bibliography{Oldroyd-B-reference}

\end{document}